\documentclass[11pt]{amsart}
\usepackage{amsfonts,amssymb,amscd,amsmath,enumerate,verbatim,calc}
\usepackage{tikz-cd}
\usepackage[all]{xy}
\usepackage{listings}
 \usepackage{hyperref}
\hypersetup{colorlinks,linkcolor={blue},citecolor={red},urlcolor={red}}  
\tikzset{mynode/.style={inner sep=2pt,fill,outer sep=0,circle}}

\usepackage[
  margin=.9in
]{geometry}

\newcommand{\m}{\mathfrak{m} }

\newcommand{\depth}{\operatorname{depth}}

\theoremstyle{plain}

\newtheorem{theorem}{Theorem}[section]
\newtheorem{corollary}[theorem]{Corollary}
\newtheorem{lemma}[theorem]{Lemma}

\theoremstyle{definition}

\newtheorem{remark}[theorem]{Remark}
\newtheorem{example}[theorem]{Example}

\theoremstyle{remark}

\usepackage{xcolor}
\usepackage{listings}

\definecolor{m2comment}{rgb}{0.4, 0.5, 0.4}
\definecolor{m2keyword}{rgb}{0.1, 0.2, 0.6}
\definecolor{m2string}{rgb}{0.6, 0.1, 0.1}
\definecolor{m2bg}{rgb}{0.97, 0.97, 0.98}

\lstdefinelanguage{Macaulay2}{
  morekeywords={needsPackage, map, ker, ideal, print, toString, isSubset, dim, depth, vars, use, tangentCone, transpose, mingens, QQ},
  sensitive=true,
  morecomment=[l]{--},
  morestring=[b]"
}

\begin{document}

\title{ Independence of length in Minimal Reductions}
 \author{Samit Pandit}
\date{\today}
\address{Department of Mathematics, Indian Institute of Technology Bombay, Powai, Mumbai 400 076, India}
\email{26D0783@math.iitb.ac.in}
\begin{abstract}
Let $(A, \mathfrak{m})$ be a $d$-dimensional Cohen--Macaulay local ring with an infinite residue field $k=\frac{A}{m}$, and let $J$ be a minimal reduction of $\mathfrak{m}$. Puthenpurakal proved that the length $\lambda(\mathfrak{m}^3 / J\mathfrak{m}^2)$ is independent of the choice of $J$, and asked whether this invariance extends to $\lambda(\mathfrak{m}^{4} / J\mathfrak{m}^3)$ under suitable hypotheses. In this paper, we generalize Puthenpurakal's proof and answer his question. Specifically, assuming that the $\mathfrak{m}$-adic completion $\widehat{A}$ admits a presentation $\widehat{A} \cong S/I$, where $(S, \eta)$ is a regular local ring and $I \subseteq \eta^3$, we prove that $\lambda(\mathfrak{m}^4 / J\mathfrak{m}^3)$ is independent of the minimal reduction $J$.
\end{abstract}
\maketitle

\section{Introduction}
\noindent
Let $(A,\mathfrak{m})$ be a $d$-dimensional Noetherian local ring .
The theory of reductions of ideals, initiated by Northcott and Rees,
plays an important role in the study of the multiplicity and Hilbert
functions of ideals. In particular, minimal reductions provide a
useful way of studying the asymptotic behaviour of powers of
$\mathfrak{m}$-primary ideals. Although a given ideal may admit several
minimal reductions, certain numerical invariants associated with
these reductions turn out to be independent of their choice.

\noindent
Throughout this paper, unless otherwise stated, we consider an
$\mathfrak{m}$-primary ideal $I$ of $A$. We assume that $A$ is
Cohen--Macaulay and that its residue field is infinite. Under these
assumptions, a minimal reduction of $I$ can be generated by $d$
sufficiently general linear combinations of a set of generators of
$I$. Let $J$ denote a minimal reduction of $I$. For an $A$-module
$N$ of finite length, we write $\lambda(N)$ for its length, while
$\mu(N)$ denotes the minimal number of generators of $N$. We also
write
\[
G_I(A)=\bigoplus_{n\geq 0}\frac{I^n}{I^{n+1}}
\]
for the associated graded ring of $A$ with respect to $I$, and
$e_0^I(A)$ for the multiplicity of $A$ relative to $I$. We denote $e_0^m(A)=e,$ where m is the unique maximal ideal of $A$

\noindent
Two fundamental numerical identities involving a minimal reduction
$J$ are
\begin{enumerate}
    \item
    \[
    \lambda(I/J)=e_0^I(A)-\lambda(A/I),
    \]
    by \cite[Theorem 4.7.6]{BH};
    
    \item
    \[
    \lambda(I^2/JI)
    =e_0^I(A)+(d-1)\lambda(A/I)-\lambda(I/I^2),
    \]
    by \cite[Lemma 1]{Valla}.
\end{enumerate}

\noindent
These identities illustrate that certain lengths involving a
minimal reduction can be computed entirely in terms of numerical
data associated with the original ideal. A stronger independence
property is known when the associated graded ring satisfies an
appropriate depth condition. More precisely, if
\[
\operatorname{depth}G_I(A)\geq d-1,
\]
then the quantity $\lambda(I^{n+1}/JI^n)$ does not depend on the
choice of the minimal reduction $J$
(see \cite[Corollary 3.9]{TM-89}). Moreover, under this depth
assumption, the coefficients of the Hilbert polynomial of $A$
with respect to $I$ admit expressions in terms of these lengths
(see \cite[Corollary 2.1]{Huneke}).

\noindent
It is natural to investigate whether such independence occurs without requiring a depth condition on the associated
graded ring. This question becomes particularly interesting for
higher powers of $I$. Indeed, the length
$\lambda(I^4/JI^3)$ need not be independent of the choice of
minimal reduction in general. For the maximal ideal, an important
result in this direction was obtained by Puthenpurakal in 2005:
for a Cohen--Macaulay local ring, the length
$\lambda(\mathfrak{m}^3/J\mathfrak{m}^2)$ is independent of the
minimal reduction $J$ of $\mathfrak{m}$.

\noindent 
Subsequently, the invariance of the next corresponding length,
namely $\lambda(\mathfrak{m}^4/J\mathfrak{m}^3)$, was investigated
by Ananthnarayan and Huneke through the framework of
$3$-standardness of the maximal ideal
(see \cite[Theorem 1.8]{AH-CH}). Their approach, however, is
developed in the equicharacteristic setting and involves
additional technical hypotheses arising from that framework.

\noindent
The present work addresses the invariance problem for
$\lambda(\mathfrak{m}^4/J\mathfrak{m}^3)$ from a different
perspective. We establish this invariance under a structural
hypothesis that does not require the ring to be equicharacteristic.
In particular, our result applies in arbitrary characteristic,
including mixed characteristic, and does not require any
restriction on the depth of the associated graded ring
$G_{\mathfrak{m}}(A)$. Furthermore, we extend the result to
higher powers up to an arbitrary fixed natural number.

\noindent
So the main theorem of this paper is as follows.
\begin{theorem}\label{thm:main}
Let $(A,\mathfrak{m})$ be a $d\geq 1$ dimensional Cohen--Macaulay local ring  with infinite residue field $k$, and let $\widehat{A}=S/I$ be a minimal Cohen presentation of its $\mathfrak{m}$-adic completion, where $(S,\mathfrak{\eta})$ is a regular local ring of dimension $v=\mu(\m)$. Assume that $I\subseteq\eta^3$. If $J$ is a minimal reduction of $\mathfrak{m}$ then we have an equality
\[
\lambda(\mathfrak{m}^4/J\mathfrak{m}^3) =e -\binom{d-1}{2}\mu(\mathfrak{m})+ (d-1)\mu(\mathfrak{m^2}) - \mu(\mathfrak{m}^3) + \binom{d-1}{3}.
\]
,where $e$ denotes the multiplicity of $\m$ wrt $A$
\end{theorem}

\section{Preliminaries}
\begin{remark}
    Throughout this paper, $\binom{m}{r}=0$ whenever $r< 0$ or $r> m$. With this convention, the Koszul complex $K_{\bullet}(\tilde{x^*};G_{\eta}(S))$ and the exact sequence \eqref{eq:1} remain valid uniformly for every $d\geq 1$.
\end{remark}

\noindent
The following result is well-known. We give a proof for the convenience of the reader.
\begin{lemma}\label{lem:main}
    Let $(S,\eta)$ be a Noetherian local ring, and let $I\subseteq\eta$ be a proper ideal of $S$. Set $A=\frac{S}{I}$. Let $\tilde{x_1},\tilde{x_2},...\tilde{x_d}\in\eta$ be elements whose images $x_1,x_2,\ldots,x_d$ form an $A$-regular sequence. If $\tilde{J}=(\tilde{x_1},\tilde{x_2},...\tilde{x_d})\subseteq S$, then $\tilde{J}\cap I=\tilde{J}I$.
\end{lemma}
\begin{proof}
    Consider the Koszul complex $K_\bullet(\tilde{x};S)$ on the sequence $\tilde{x}=\tilde{x_1},\ldots,\tilde{x_d}$. Tensoring $K_\bullet(\tilde{x};S)$ with $A=\frac{S}{I}$ yields the Koszul complex $K_\bullet({x};A)$. Since $x_1,\ldots,x_d$ is an $A$-regular sequence, we have $H_1(K_\bullet({x};A))=0$.
    On the other hand, from the short exact sequence $0 \longrightarrow I \longrightarrow S \longrightarrow A \longrightarrow 0$,tensoring with $K_\bullet(\tilde{x};S)$ gives the long exact sequence in homology;
$$\cdots \longrightarrow H_1(K_\bullet(\mathbf{x}; A)) \longrightarrow H_0(K_\bullet(\tilde{\mathbf{x}}; I)) \longrightarrow H_0(K_\bullet(\tilde{\mathbf{x}}; S))\longrightarrow \cdots$$
Using $H_1(K_\bullet({x};A))=0$ and identifying $H_0(K_\bullet(\tilde{x};M))\cong M/\tilde{J}M$ for any $S$-module $M$, the map $I/\tilde{J}I \rightarrow S/\tilde{J} $ is injective. Thus, its kernel $(\tilde{J}\cap I)/\tilde{J}I=0$.This gives the required result.
\end{proof}
\section{Proof of the Main Theorem}

\begin{proof}
The map $A\to\widehat{A}$ is faithfully flat, preserves dimension and Cohen--Macaulayness, and induces natural isomorphisms $\mathfrak{m}^r/\mathfrak{m}^{r+1}\cong \hat{\mathfrak{m}}^{r}/\hat{\mathfrak{m}}^{r+1}$, $J\mathfrak{m}^{2}/J\mathfrak{m}^{3} \cong \hat{J}\hat{\mathfrak{m}}^{2}/\hat{J}\hat{\mathfrak{m}}^{3}$. Thus, without loss of generality, we may assume $A$ is complete. Thus, $A=\widehat{A}=\frac{S}{I}$.

\noindent
Since $\mathfrak{m}$ is an $\mathfrak{m}$-primary ideal, its analytic spread is $\dim(A)$. Also, since $k$ is infinite, $\mu({J})$= $\operatorname{spread}$ ($\mathfrak{m}$)=dim(A). Thus, let $J=(x_1,...x_d)$

\noindent
We claim that it suffices to construct an exact sequence
\begin{equation}\label{eq:1}
0 \longrightarrow\left(\frac{A}{\mathfrak{m}} \right)^{\binom{d}{3}}\xrightarrow{\overline{\partial}_3^A} \left(\frac{\mathfrak{m}}{\mathfrak{m^2}} \right)^{\binom{d}{2}} \xrightarrow{\overline{\partial}_2^A} \left( \frac{\mathfrak{m^2}}{\mathfrak{m}^3} \right)^d \xrightarrow{\overline{\partial}_1^A} \frac{J\mathfrak{m^2}}{J\mathfrak{m}^3} \longrightarrow 0
\end{equation}
\noindent
where  the maps $\overline{\partial}_{r}^{A}$ ($r = 1, 2, 3$) are induced by the Koszul differential on $x_1, \dots, x_d$:
\noindent
\begin{align*}
&\overline{\partial}_1^A(\overline{w}_1, \dots, \overline{w}_d) = \sum_{i=1}^d \overline{x_i w_i} \in \frac{J\mathfrak{m}^2}{J\mathfrak{m}^3} \quad \text{for } \overline{w}_i \in \frac{\mathfrak{m}^2}{\mathfrak{m}^3},& \\[2pt]
&\overline{\partial}_2^A\big((\overline{y}_{ij})_{1 \le i < j \le d}\big) = \left( \sum_{j > i} \overline{x_j y_{ij}} - \sum_{k < i} \overline{x_k y_{ki}} \right)_{i=1}^d \in \left(\frac{\mathfrak{m}^2}{\mathfrak{m}^3}\right)^d \quad \text{for } \overline{y}_{ij} \in \frac{\mathfrak{m}}{\mathfrak{m}^2}, \\[2pt]
\overline{\partial}_3^A\big((\overline{c}_{ijk})_{1 \le i < j < k \le d}\big) &= \left( \sum_{k > j} \overline{x_k c_{ijk}} - \sum_{i < l < j} \overline{x_l c_{ilj}} + \sum_{m < i} \overline{x_m c_{mij}} \right)_{1 \le i < j \le d} \in \left(\frac{\mathfrak{m}}{\mathfrak{m}^2}\right)^{\binom{d}{2}} \quad \text{for } \overline{c}_{ijk} \in \frac{A}{\mathfrak{m}}.
\end{align*}
\noindent
Suppose that the claimed exact sequence exists. We then prove the result as follows: The exact sequence \eqref{eq:1} gives that
\begin{equation}\label{eq:2}
\lambda\left(\frac{J\mathfrak{m^2}}{J\mathfrak{m}^3}\right) =\binom{d}{3}- \binom{d}{2}\mu(\mathfrak{m}) + {d}\mu(\mathfrak{m^2})
\end{equation}

\noindent
We also have
\begin{align*}
\lambda(J\mathfrak{m^2}/J\mathfrak{m}^3) &= \lambda(A/J\mathfrak{m}^3) - \lambda(A/J\mathfrak{m^2}) \\
&= \lambda(A/\mathfrak{m}^3) + \lambda(\mathfrak{m}^3/J\mathfrak{m}^3) - \lambda(A/\mathfrak{m}^2) - \lambda(\mathfrak{m}^2/J\mathfrak{m^2}) \\
&= \lambda(\mathfrak{m}^2/\mathfrak{m}^3) + \lambda(\mathfrak{m}^3/J\mathfrak{m}^3) - \lambda(\mathfrak{m}^2/J\mathfrak{m^2}) \\
&= \mu(\mathfrak{m}^2) + \lambda(\mathfrak{m}^3/\mathfrak{m}^4)+\lambda(\mathfrak{m}^4/J\mathfrak{m^3})-\lambda(\mathfrak{m}^2/\mathfrak{m^3}) -\lambda(\mathfrak{m}^3/J\mathfrak{m^2})
\\
&=\mu(\mathfrak{m}^3)+\lambda(\mathfrak{m}^4/J\mathfrak{m^3})-\lambda(\mathfrak{m}^3/J\mathfrak{m^2})\\
&=\mu(\mathfrak{m}^3)+\lambda(\mathfrak{m}^4/J\mathfrak{m^3})-(e +(d-1) \mu(\mathfrak{m})-\mu(\mathfrak{m^2}) - \binom{d-1}{2})\quad\text{(by\cite[Theorem 1]{TP-05})}
\end{align*}

\noindent
So by \eqref{eq:2} we get
\begin{align*}
\mu(\mathfrak{m}^3) + \lambda(\mathfrak{m}^4/J\mathfrak{m}^3) &=\binom{d}{3}- \binom{d}{2}\mu(\mathfrak{m}) + {d}\mu(\mathfrak{m^2})+(e +(d-1) \mu(\mathfrak{m})-\mu(\mathfrak{m^2}) - \binom{d-1}{2})  \\
&= e-\binom{d-1}{2}\mu(\mathfrak{m})+ (d-1)\mu(\mathfrak{m^2})  + \binom{d-1}{3}
 \\
&= (d - 1)\mu(\mathfrak{m^2}) + e - \binom{d - 1}{2}\mu(\mathfrak{m})+\binom{d - 1}{3}
\end{align*}
It remains to construct the exact sequence \eqref{eq:1}.\\
The map $A\to\widehat{A}$ is faithfully flat, preserves dimension and Cohen--Macaulayness, and induces natural isomorphisms $\mathfrak{m}^r/\mathfrak{m}^{r+1}\cong \hat{\mathfrak{m}}^{r}/\hat{\mathfrak{m}}^{r+1}$, $J\mathfrak{m}^{2}/J\mathfrak{m}^{3} \cong \hat{J}\hat{\mathfrak{m}}^{2}/\hat{J}\hat{\mathfrak{m}}^{3}$. Thus, without loss of generality, we may assume $A$ is complete. Thus, $A=\widehat{A}=\frac{S}{I}$.

\noindent
Since $\mathfrak{m}$ is an $\mathfrak{m}$-primary ideal, its analytic spread is $\dim(A)$. Also, since $k$ is infinite, $\mu({J})$= $\operatorname{spread}$ ($\mathfrak{m}$)=dim(A). Thus, let $J=(x_1,...x_d)$. So $x_1,x_2,\cdots x_d$ is a system of parameters. Since A is Cohen-Macaulay ,it is a regular sequence.  let $\tilde{x_1},\tilde{x_2},...\tilde{x_d}$ be the preimage of $x_1,x_2,...x_d$ in $S$. Set $\tilde{J}=(\tilde{x_1},\tilde{x_2},...\tilde{x_d})\subseteq S$. Set \(J = (x_1, \dots, x_d) \subseteq \mathfrak{m}\). Since $x_1,x_2,...x_d$  is $A$-regular, we have \(\operatorname{Tor}_i^S(A, S/\tilde{J}) \cong H_i(\mathbf{{x}}; A) = 0\) for all $i > 0$, so tensoring a minimal free $S$-resolution of $A$ with $S/\tilde{J}$ yields \(\operatorname{proj\,dim}_{S/\tilde{J}}(A/JA) = \operatorname{proj\,dim}_S(A) < \infty\). Applying the Auslander--Buchsbaum formula \cite[Theorem~1.3.3]{BH} over both $S$ and $S/\tilde{J}$ gives
\(\mathrm{depth}\>(S/\tilde{J})=\>\mathrm{proj}\,\mathrm{dim}\>{}_{S/\tilde{J}}(A/JA)+\>\mathrm{depth}\>(A/JA)=\>\mathrm{proj}\,\mathrm{dim}\>{}_{S}(A)+\>\mathrm{depth}\>(A)-d=\>\mathrm{depth}\>(S)-d,\)
and hence \(\tilde{x_1}, \dots, \tilde{x_d}\) is an $S$-regular sequence. Since $J$ is a minimal reduction of $\mathfrak{m}$,the images $x_1^*,....x_d^*$ are linearly independent in $\frac{\mathfrak{m}}{\mathfrak{m}^2}$. Because $I\subseteq\eta^3\subseteq\eta^2$,the quotient map $S\rightarrow\frac{S}{I}=A$  induces a well defined isomorphism $\eta/\eta^{2} \cong\mathfrak{m}/\mathfrak{m}^{2}$. Since $\tilde{x_1},\tilde{x_2},\ldots,\tilde{x_d}$ is a regular sequence in $S$, it is  part of a regular system of parameters.

\noindent
Since $\tilde{x_1},\tilde{x_2},..\tilde{x_d}$ is a part of a regular system of Parameters of a regular local ring S,their initial forms $\tilde{x_1^*},\tilde{x_2^*},..\tilde{x_d^*}$ form a regular sequence in the polynomial ring $G_{\eta}(S)\cong k[T_1,T_2,...T_v]$. Hence, the Koszul complex $K_{\bullet}(\tilde{x^*};G_{\eta}(S))$ is exact in all positive degrees.Taking its degree-3 component yields the exact sequence of $k=A/\m$-vector spaces:
$$0 \longrightarrow k^{\binom{d}{3}} \xrightarrow{\overline{\partial}_3^S} (\eta/\eta^2)^{\binom{d}{2}} \xrightarrow{\overline{\partial}_2^S} (\eta^2/\eta^3)^d \xrightarrow{\overline{\partial}_1^S} \tilde{J}\eta^2/\tilde{J}\eta^3 \longrightarrow 0.$$
\noindent
where, $\overline{\partial}_1^S, \overline{\partial}_2^S, \overline{\partial}_3^S$ denote the degree-$3$ Koszul differentials of $K_{\bullet}(\tilde{\mathbf{x}}^*; G_{\eta}(S))$ defined analogously using $\tilde{x}_1, \dots, \tilde{x}_d$.

\noindent
Since $I\subseteq\eta^3$, the naturally induced surjective maps $\frac{\eta}{\eta^2}\rightarrow\frac{\mathfrak{m}}{\mathfrak{m}^2}$and $\frac{\eta^2}{\eta^3}\rightarrow\frac{\mathfrak{m}2}{\mathfrak{m}^3}$ have zero kernels and are therefore isomorphisms. This gives a commutative diagram with first three  vertical isomorphisms.

\begin{tikzcd}
0 \arrow[r] & k^{\binom{d}{3}} \arrow[r, "\overline{\partial}_3^S"] \arrow[d, equal] & (\mathfrak{\eta}/\mathfrak{\eta}^2)^{\binom{d}{2}} \arrow[r, "\overline{\partial}_2^S"] \arrow[d, equal, "\cong"] & (\mathfrak{\eta}^2/\mathfrak{\eta}^3)^d \arrow[d, equal, "\cong"] \\
0 \arrow[r] & k^{\binom{d}{3}} \arrow[r, "\overline{\partial}_3^A"] & (\mathfrak{m}/\mathfrak{m}^2)^{\binom{d}{2}} \arrow[r, "\overline{\partial}_2^A"] & (\mathfrak{m}^2/\mathfrak{m}^3)^d
\end{tikzcd}.

\noindent
Because the top row is exact and all three vertical maps are isomorphisms, the bottom row is exact at $k^{\binom{d}{3}}$ and at $(\mathfrak{m}/\mathfrak{m}^2)^{\binom{d}{2}}$. It is also easy to see exactness at $\frac{Jm^2}{Jm^3}$, because by definition every element of $Jm^2$ is a sum of product of elements of J and $\mathfrak{m}^2$, of the form $\sum_{i=1}^{d} x_i y_i$. Indeed, take the $d$-tuple $(y_1,..y_d)$ as preimage. So the map is surjective.

\noindent
We now prove the nontrivial part, namely exactness at $(\m^2/\m^3)^{d}$. It is easy to see that  \eqref{eq:1} is a complex. So we always have $im(\overline{\partial}_2^A)\subseteq ker(\overline{\partial}_1^A)$. For the converse, let $\overline{w}=(\overline{w_1},\ldots,\overline{w_d})\in \ker(\overline{\partial}_1^A)\subseteq (\m^2/\m^3)^d$. Take the preimage $\tilde{w_i} \in \eta^2$ of ${w_i}$. Then $\overline{\partial}_1^A(\overline{w})=0$ in $\frac{J\m^2}{J\m^3}$ means $\sum_{i=1}^{d} x_i w_i \in J\m^3$.

\noindent
Now $\pi^{-1}(J\m^3)=\tilde{J}\eta^3+I$. So $\sum_{i=1}^{d} \tilde{x_i} \tilde{w_i} \in\tilde{J}\eta^3+I$\\
Thus we can write $\sum_{i=1}^{d} \tilde{x_i} \tilde{w_i}=\sum_{i=1}^{d} \tilde{x_i} {u_i}+f$ for $u_i\in\eta^3$ and $f\in I$. Rearranging gives $f=\sum_{i=1}^{d} \tilde{x_i} (\tilde{w_i}-u_i)\in\tilde{J}\cap I$. Now from \ref{lem:main} , $f\in\tilde{J}\cap I=\tilde{J}I\subseteq\tilde{J}\eta^3$.

\noindent
Hence we can write $f=\sum_{i=1}^{d} \tilde{x_i} {v_i}$ for $v_i\in\eta^3$. Substituting this back yields $\sum_{i=1}^{d} \tilde{x_i} (\tilde{w_i}-u_i-v_i)=0$ in $S$.Now since $u_i+v_i\in\eta^3$, the tuple $(\overline{\tilde{w_1}},\overline{\tilde{w_2}},...\overline{\tilde{w_d}})\in (\frac{\eta^2}{\eta^3})^d$ lies in $\ker(\overline{\partial}_1^S)=im(\overline{\partial}_2^S)$.By the isomorphism  $(\eta^2/\eta^{3})^d \cong(\mathfrak{m^2}/\mathfrak{m}^{3})^d$, it is clear that the image of $(\overline{\tilde{w_1}},\overline{\tilde{w_2}},...\overline{\tilde{w_d}}) $ is$ (\overline{w_1},\overline{w_2},...\overline{w_d}) \in im(\overline{\partial}_2^A)$. This proves the exactness of \eqref{eq:1}.
\end{proof}
\begin{remark}
    Note that in the case $d=1,J=(x_1)$ is principal where $x_1$ is a non-zero divisor, so $ \lambda(\m^4/J\m^3)=\lambda(A/J)-\mu(\m^3)=e-\mu(\m^3)$ holds unconditionally without $I\subseteq\eta^3$.
\end{remark}
\section{Applications and Examples}

\noindent
Recall that for a minimal reduction $J$ of $m$, the reduction number of $\m$ w.r.t. $J$ is defined as $r_J(\m)=\min\{n\geq 0\mid \m^{n+1}=J\m^n\}$.

\noindent
While $r_J(\m)$ is independent of $J$ whenever depth $G_\m(A)\geq d-1$(see \cite[Corollary 3.9]{TM-89}), it is well known that $r_J(\m)$ can vary with $J$ when depth $G_m(A)< d-1$. As an immediate consequence of Theorem \ref{thm:main} We obtain the following corollary related to invariance of reduction number up to 3 without any assumption on depth $G_\m(A)$.
\begin{corollary}\label{corollary regarding compl}
  Let $(A, \mathfrak{m})$ be a Cohen--Macaulay local ring of dimension $d \geq 1$ with infinite residue field, and let $\widehat{A} \cong S/I$ be a minimal Cohen presentation of its $\mathfrak{m}$-adic completion, where $(S, \eta)$ is a regular local ring. Assume that $I \subseteq \eta^3$.
\begin{enumerate}
    \item[(1)] If $r_J(\mathfrak{m}) \leq 3$ for some minimal reduction $J$ of $\mathfrak{m}$, then $r_{J'}(\mathfrak{m}) = r_J(\mathfrak{m})$ for every minimal reduction $J'$ of $\mathfrak{m}$.
    \item[(2)] In particular, $\mathfrak{m}^4 = J\mathfrak{m}^3$ for some minimal reduction $J$ of $\mathfrak{m}$ if and only if
    \[
    e - \binom{d-1}{2}\mu(\mathfrak{m}) + (d-1)\mu(\mathfrak{m}^2) - \mu(\mathfrak{m}^3) + \binom{d-1}{3} = 0,
    \]
    in which case $\mathfrak{m}^4 = J'\mathfrak m^3$ for every minimal reduction $J'$ of $\mathfrak{m}$.
\end{enumerate}  
\end{corollary}
\begin{proof}
  For any minimal reduction $J$ of $\m$ and any integer $n\geq 0$,we have  $r_J(\m)\leq n $ iff $\m^{n+1}=J\m^n$, which is equivalent to $\lambda(\m^{n+1}/J\m^n)=0$.\\
  It is already known $\lambda(\m^{n+1}/J\m^n)$ is independent of $J$ for $n=0$(see \cite[Theorem 4.7.6]{BH}), $n=1$ (see \cite[Lemma 1]{Valla}) and $n=2$ (see \cite[Theorem 1]{TP-05}) .Consequently ,the condition $r_J(\m)=0,r_J(\m)=1,r_J(\m)=2$ are each independent of choice of minimal reduction $J$. Now by theorem \ref{thm:main}, since $I \subseteq\eta^3$, the length $\lambda(\m^{4}/J\m^3)$ is also independent of $J$. Therefore $\lambda(\m^{4}/J\m^3)$=0 for one minimal reduction $J$ if and only if it vanishes for every other minimal reduction $J^\prime$,establishing $(2)$ and showing that $r_J(\m)\leq 3 $ is independent of $J$. Combining this with the invariance for $n\leq 2$,it follows that if $r_J(\m)= 3 $ for some minimal reduction , then for every other minimal reduction, reduction number is also 3.
  \end{proof}
  \begin{remark}
    However, standard invariance theorem for $r_J(\m)$ require control of $\operatorname{depth} G_{\mathfrak{\m}}(A)$, which is often hard to compute. Corollary \ref{corollary regarding compl} shows that one can drop all depth assumptions on  $G_\m(A)$ if the defining ideal $I$ of $\widehat{A}$ is generated in degree $\geq 3$.  
  \end{remark}
  
\noindent
Now we  generalize  Theorem \ref{thm:main}
\begin{theorem}\label{thm:Generalize}
Let $(A,\mathfrak{m})$ be a Cohen--Macaulay local ring of dimension $d \geq 1$ with infinite residue field, and let $\widehat{A}=S/I$ be a minimal Cohen presentation of its $\mathfrak{m}$-adic completion, where $(S,\mathfrak{\eta})$ is a regular local ring of dimension $v=\mu(\m)$. Assume that $I\subseteq \eta^n$. If $J$ is a minimal reduction of $\mathfrak{m}$, then
$\lambda(\mathfrak{m}^{n+1}/J\mathfrak{m}^n)$ is independent of $J$. 
    
\end{theorem}
\begin{proof}
We prove the result by induction on $n$. For n=0 (see \cite[Theorem 4.7.6]{BH}), for $n=1$ (see \cite[Lemma 1]{Valla}), for $n=2$ (see \cite[Theorem-1]{TP-05}), for $n=3$ (see \ref{thm:main}). So we may assume that the result holds for $n$. We now prove it for $n+1$. Assume $I\subseteq\eta^{n+1}$. Then $I\subseteq\eta^n$, so by induction hypothesis  $\lambda(\frac{\mathfrak{m^{n+1}}}{J\mathfrak{m}^{n}})$ is independent of $J$.
Here, we use the same construction as in Theorem \ref{thm:main}. We claim that it suffices to construct an exact sequence
\begin{equation}\label{eq:3}
0 \longrightarrow\left(\frac{A}{\mathfrak{m}} \right)^{\binom{d}{n+1}}\xrightarrow{\overline{\partial}_{n+1}^A} \left(\frac{\mathfrak{m}}{\mathfrak{m^2}} \right)^{\binom{d}{n}}\cdots \xrightarrow{\overline{\partial}_{2}^A} \left( \frac{\mathfrak{m^n}}{\mathfrak{m}^{n+1}} \right)^d \xrightarrow{\overline{\partial}_1^A} \frac{J\mathfrak{m^n}}{J\mathfrak{m}^{n+1}} \longrightarrow 0
\end{equation}
Suppose that the claimed exact sequence exists. Then the exact sequence \eqref{eq:3} shows that $\lambda(\frac{J\mathfrak{m^n}}{J\mathfrak{m}^{n+1}})$ is independent of the minimal reduction $J$.
We also have
\begin{align*}
\lambda(J\mathfrak{m^n}/J\mathfrak{m}^{n+1}) &= \lambda(A/J\mathfrak{m}^{n+1}) - \lambda(A/J\mathfrak{m^n}) \\
&= \lambda(A/\mathfrak{m}^{n+1}) + \lambda(\mathfrak{m}^{n+1}/J\mathfrak{m}^{n+1}) - \lambda(A/\mathfrak{m}^n) - \lambda(\mathfrak{m}^n/J\mathfrak{m^n}) \\
&= \lambda(\mathfrak{m}^n/\mathfrak{m}^{n+1}) + \lambda(\mathfrak{m}^{n+1}/J\mathfrak{m}^{n+1}) - \lambda(\mathfrak{m}^n/J\mathfrak{m^n}) \\
&= \mu(\mathfrak{m}^n) + \lambda(\mathfrak{m}^{n+1}/\mathfrak{m}^{n+2})+\lambda(\mathfrak{m}^{n+2}/J\mathfrak{m^{n+1}})-\lambda(\mathfrak{m}^n/\mathfrak{m^{n+1}}) -\lambda(\mathfrak{m}^{n+1}/J\mathfrak{m^n})
\\
&=\mu(\mathfrak{m}^{n+1})+\lambda(\mathfrak{m}^{n+2}/J\mathfrak{m^{n+1}})-\lambda(\mathfrak{m}^{n+1}/J\mathfrak{m^n})\\
\end{align*}
Rearranging $\lambda(\mathfrak{m}^{n+2}/J\mathfrak{m^{n+1}})=\lambda(J\mathfrak{m^n}/J\mathfrak{m}^{n+1})+\lambda(\mathfrak{m}^{n+1}/J\mathfrak{m^n})-\mu(\mathfrak{m}^{n+1})$.
The first term of the r.h.s independent of $J$ from exact sequence \eqref{eq:3}, 2nd term is independent of $J$ by induction hypothesis, and the 3rd term is obviously independent of $J$. So $\lambda(\mathfrak{m}^{n+2}/J\mathfrak{m^{n+1}})$ is independent of $J$. Thus, the result holds for $n+1$.

\noindent
Now for proving the exactness of \eqref{eq:3}, we do the same as proving \eqref{eq:1}. Since $I\subseteq\eta^{n+1}\subseteq\cdots\subseteq\eta^2$, the surjective maps $\frac{\eta}{\eta^2}\rightarrow\frac{\m}{\m^2}$, $\frac{\eta^2}{\eta^3}\rightarrow\frac{\m^2}{\m^3}\cdots$, $\frac{\eta^{n-1}}{\eta^{n}}\rightarrow\frac{\m^{n-1}}{\m^{n}}$,$\frac{\eta^{n}}{\eta^{n+1}}\rightarrow\frac{\m^{n}}{\m^{n+1}}$ have zero kernels and are therefore isomorphisms.This gives a commutative diagram with first $n$ vertical isomorphisms.

\begin{tikzcd}
0 \arrow[r] & k^{\binom{d}{n+1}} \arrow[r, "\overline{\partial}_{n+1}^S"] \arrow[d, equal] & (\mathfrak{\eta}/\mathfrak{\eta}^2)^{\binom{d}{n}} \arrow[r, "\overline{\partial}_{n}^S"] \arrow[d, equal, "\cong"] & (\mathfrak{\eta}^2/\mathfrak{\eta}^3)^{\binom{d}{n-1}} \arrow[d, equal, "\cong"]& \cdots (\mathfrak{\eta}^{n-1}/\mathfrak{\eta}^{n})^{\binom{d}{2}}\arrow[r, "\overline{\partial}_{2}^S"] \arrow[d, equal, "\cong"]&(\mathfrak{\eta}^n/\mathfrak{\eta}^{n+1})^d\arrow[d, equal, "\cong"]\\
0 \arrow[r] & k^{\binom{d}{n+1}} \arrow[r, "\overline{\partial}_{n+1}^A"] & (\mathfrak{m}/\mathfrak{m}^2)^{\binom{d}{n}} \arrow[r, "\overline{\partial}_{n}^A"] & (\mathfrak{m}^2/\mathfrak{m}^3)^{\binom{d}{n-1}} & \cdots (\mathfrak{m}^{n-1}/\mathfrak{m}^{n})^{\binom{d}{2}}\arrow[r, "\overline{\partial}_{2}^A"] &(\mathfrak{m}^n/\mathfrak{m}^{n+1})^d. 
\end{tikzcd}.

\noindent
Then, by exactly the same argument as Theorem \ref{thm:main}, exactness at $(\mathfrak{m}^{n}/\mathfrak{m}^{n+1})^d$ and surjectivity

\noindent
follows.So \eqref{eq:3} is exact.
\end{proof}
\begin{remark}
 So if $I\subseteq\eta^n$, then $I\subseteq\eta^{n-1},\cdots$ $I\subseteq\eta^3$. So $\lambda(\mathfrak{m}^{n+1}/J\mathfrak{m}^n)$,$\lambda(\mathfrak{m}^{n}/J\mathfrak{m}^{n-1}),\cdots$ $\lambda(\mathfrak{m}^{4}/J\mathfrak{m}^{3})$,
 $\lambda(\mathfrak{m}^{3}/J\mathfrak{m}^{2})$, $\lambda(\mathfrak{m}^{2}/J\mathfrak{m})$ all are independent of the minimal reduction $J$. So we conclude that if $I\subseteq\eta^n$ then, $\lambda(\mathfrak{m}^{k+1}/J\mathfrak{m}^k)$ is independent of the minimal reduction $J$ for all $k\leq n$.
\end{remark}.

\noindent
We now give examples illustrating different situations.
\begin{example}\textbf{ $\depth G_\m(A) < d-1$ but $I\subseteq \eta^3$ }

\noindent
Let $S=K[[x_1,y_1,z_1,x_2,y_2,z_2]]$ with maximal ideal $\eta=(x_1,y_1,z_1,x_2,y_2,z_2)$. Assume that $K$ is an infinite field. $A=\frac{S}{I}\cong K[[t^{14},t^{15},t^{53},s^{14},s^{15},s^{53}]]$  defined by the kernel $I$ of the $K$ algebra homomorphism $\phi:S\rightarrow K[[t,s]]$ sending $(x_1,y_1,z_1,x_2,y_2,z_2)$ to $(t^{14},t^{15},t^{53},s^{14},s^{15},s^{53})$. I computed this using Macaulay2. This gives $\dim A=2$,$\depth A=2$,$\dim G_\m(A)=2$ but $\depth G_\m(A)=0$.

\noindent
Let $\frac{A}{\m}=k$. In the paper of  Ananthnarayan and Huneke (see \cite[Theorem 1.8]{AH-CH}), in case of $\operatorname{char}(k) =0$, their result requires that $A$ be an absolute domain(i.e $G=G_\m(A)$ is a domain), and in the case of $\operatorname{char}(k) >0$, requires $G=G_\m(A)$ is reduced.

\noindent
The following two examples show that the above  condition (see \cite[Theorem 1.8]{AH-CH}) does not imply the condition of Thorem \ref{thm:main}. i.e., the condition of Thorem \ref{thm:main} is independent.

\begin{example}
  Let $A=\frac{K[[x,y,z]]}{xy(x+y)}$, and assume that $\operatorname{char}(K)=0$. Since $K[[x,y,z]]$ is a complete Noetherian local ring,  every ideal is closed by Krull's intersection theorem. So $A=\hat{A}=\frac{K[[x,y,z]]}{xy(x+y)}$. Thus, in this case $A=\hat{A}=\frac{S}{I}$, where $I=xy(x+y)$. Clearly $I\subseteq\eta^3$, Where $\eta$ is the unique maximal ideal of $K[[x,y,z]]$. So Theorem \ref{thm:main} is satisfied. Now we show that the condition in ( \cite[Theorem 1.8]{AH-CH}) is not satisfied.
  
\noindent
  Recall that $G_\m(A)\cong\frac{G_\eta(S)}{I^*}$ where ${G_\eta(S)}\cong K[x,y,z]$ since $S$ is a regular local ring, so the associated graded ring is isomorphic to polynomial ring and $I^*$ is the initial ideal of $I$. Since $I$ is generated by a single homogeneous polynomial of degree $3$, the initial form of this generator is itself, so $I^*=(xy(x+y))$. Therefore,

$$G=G_\m(A)\cong \frac{K[x,y,z]}{(xy(x+y))}$$.

\noindent
One can see that $Spec(G)$ is the union of three planes $(x=0,y=0 ,x+y=0)$ meeting along the line $x=y=0$. Thus $G$ is reduced and connected in codimension one, but $G$ is not an integral domain since $xy\neq 0$,$x+y\neq 0$, but their product is $0$ in $G$. So G is not an integral domain. So $A$ is not an absolute domain.
\begin{example}
  Let $K$ be any infinite field (of characteristic $0$ or $p>0$). Consider the hypersurface ring:
  $$A=\frac{K[[x,y,z]]}{(x^3)}$$ Clearly $A$ is complete intersection of dim=2, so it is Cohen--Macaulay of dim=2 and it is also complete. Thus, $A=\hat{A}=\frac{S}{I}$, where $S=K[[x,y,z]]$ is a regular local ring with maximal ideal $\eta=(x,y,z)$ and $I=(x^3)$. Clearly, $I\subseteq\eta^3$. Since $I=(x^3)$ is homogeneous so associated graded ring $G=G_\m(A)\cong\frac{K[x,y,z]}{(x^3)}$.
  Thus, $G$ is clearly nonreduced, since $x^3=0$ . So it fails the hypothesis of (see \cite[Theorem 1.8]{AH-CH}).
\end{example}

\end{example}

\end{example}

\section{Acknowledgement}
The  author gratefully acknowledges  Prof. Tony Joseph Puthenpurakal for his paper (see \cite[Theorem 1]{TP-05}), which was the main motivation for this result and his valuable discussion. The author is also grateful to NBHM for their support (Ref. No: 0203/4(10)/2026-R\&D-II/7638) .   
   
\section{References}
\renewcommand{\refname}{}

\vspace{-0.6em}
\end{document}